\documentclass{amse-arXiv}

\usepackage{graphics}
\usepackage{graphicx}

\numberwithin{equation}{section} 

\begin{document}


\abovedisplayskip 6pt plus 2pt minus 2pt \belowdisplayskip 6pt
plus 2pt minus 2pt
\def\vsp{\vspace{1mm}}
\def\th#1{\vspace{1mm}\noindent{\bf #1}\quad}
\def\proof{\vspace{1mm}\noindent{\it Proof}\quad}
\def\no{\nonumber}
\newenvironment{prof}[1][Proof]{\noindent\textit{#1}\quad }
{\hfill $\Box$\vspace{0.7mm}}
\def\q{\quad} \def\qq{\qquad}
\allowdisplaybreaks[4]

\newcommand\RR{\mathbb{R}}
\newcommand\Domain{\Omega}
\newcommand\NN{\mathbb{N}}

\newcommand\Mean{\text{E}}
\newcommand\PP{\mathbb{P}}
\newcommand\Filter{\mathcal{F}}
\newcommand\Sample{\mathcal{E}}

\newcommand\vx{\boldsymbol{x}}
\newcommand\vy{\boldsymbol{y}}
\newcommand\vz{\boldsymbol{z}}
\newcommand\ud{\textup{d}}
\newcommand\vA{\mathsf{A}}
\newcommand\vc{\boldsymbol{c}}
\newcommand\vb{\boldsymbol{b}}
\newcommand\valpha{\boldsymbol{\alpha}}
\newcommand\vbeta{\boldsymbol{\beta}}
\newcommand\vB{\mathsf{B}}
\newcommand\Aset{\mathcal{A}}

\newcommand\Leb{\mathrm{L}}

\newcommand{\norm}[1]{\left\lVert#1\right\rVert}
\newcommand{\abs}[1]{\left\lvert#1\right\rvert}


\AuthorMark{Qi Ye}                             

\TitleMark{Stochastic Approximation by Positive Definite Tensors}  

\title{Stochastic Approximation by Positive Definite Tensors      
\footnote{Supported by and Natural Science Foundation of China \# 12571102 and Guangdong Basic and Applied Basic Research Foundation \# 2024A1515012288}
}                  

\author{Qi \uppercase{Ye}}             
    {School of Mathematical Sciences, South China Normal University, Guangzhou 510631, China\\
    E-mail\,$:$ yeqi@m.scnu.edu.cn}


\maketitle%

\Abstract{
Based on observed data simulated by stochastic models, we construct estimators at unobserved locations using positive definite tensors. As an integration idea of kriging interpolation and meshfree approximation, the positive definite tensors are computed by positive definite multi-kernels of stochastic processes related to the stochastic models.
Moreover, we introduce optimal recovery and error analysis of the estimators by the theory of regularized learning in Banach spaces for linear-functional data.
}      


\MRSubClass{62H11, 65D05, 68Q32}      

\section{Introduction}

In this article, we introduce a novel idea to approximate expectations of stochastic models at unobserved locations based on collecting, simulating or analysing data, such as spatial statistics and geospatial analysis.
Recently, we develop an extended concept of reproducing kernel Banach spaces for machine learning in \cite{XuYe2019,ZhangXuZhang2009}. Moreover, we discover a correlation of positive definite tensors and meshfree approximation by the theory of reproducing kernel Banach spaces in \cite{ChenFuLiYe2024,LiWeiYe2022,MoWeiYe2024,Ye2023}.
This work focuses on the constructions of estimators based on deterministic structures.
We already know that the formulas of meshfree approximation and kriging interpolation are the identical forms dependent on positive definite matrixes driven by positive definite kernels in \cite{ScheuererSchabackSchlather2013}.
Thus, we will discuss approximation approaches with positive definite tensors driven by positive definite multi-kernels based on stochastic structures.

We focus on a stochastic model, that is,
\[
f(\vx):=\Mean\left(US_{\vx}\right),\quad\text{for }\vx\in\Domain\subseteq\RR^d,
\]
where $U$ is an unknown random variable and $S$ is a stochastic process correlated to $U$.
This model shows that the deterministic $f$ is constructed by the stochastic $U$ and $S$.
The application of this model spans several subfields within geography.
For example of urban planning or environmental science, $U$ represents an initial population density or annual rainfall,
and $S$ represents a spatial growth process or spatial temperature variation.
Thus, we consider input and output data given by the model, that is,
\[
\left(\vx_1,y_1\right),\left(\vx_2,y_2\right),\ldots,\left(\vx_n,y_n\right),
\]
where $y_i$ is output data related to $f(\vx_i)$, for example, $y_i=f(\vx_i)$ or $y_i=f(\vx_i)+\epsilon_i$.
By a similar argument in \cite{WangXu2021,Ye2025}, we can equivalently transfer the classical data to stochastic data, that is,
\[
\left(S_{\vx_1},y_1\right),\left(S_{\vx_2},y_2\right),\ldots,\left(S_{\vx_n},y_n\right),
\]
where $S_{\vx_i}$ is seen as input linear-functional data.
By employing the theory of regularized learning in \cite{Ye2025},
we will construct estimators of the model at unobserved locations using linear-functional data.
In other words, the stochastic data are seen as the training data to adaptively recover the unknown function $f$.
In the same manner of kriging interpolation, we here will not employ any theorem of reproducing kernel Banach spaces to investigate the properties of the estimators including optimal recovery and error analysis.
Moreover, the numerical examples of synthetic data and real-world data provide compelling evidences of stability and feasibility of the estimators based on Gaussian kernels and Brownian bridge kernels.

\section{Notations and Preliminaries}\label{sec:NotPre}

\subsection{Random Variables and Stochastic Processes}\label{sec:RanvarStoPro}

We clarify some notations and concepts of random variables and stochastic processes.
Let $(\Sample,\Filter,\PP)$ be a probability space.
To simplify discussions, we assume that \emph{all} random variables are defined on the same probability space $(\Sample,\Filter,\PP)$.

Let $p,q>1$ such that $1/p+1/q=1$.
Specially, if $p=m/(m-1)$, then $q=m$, where $m\in\NN$.
Let $\Leb_p(\PP)$ be composed of $p$-integrable random variables on $(\Sample,\Filter,\PP)$, that is, $\Mean\left(\abs{V}^p\right)<\infty$ for $V\in\Leb_p(\PP)$.
Thus, the norm of $\Leb_p(\PP)$ is defined by $\norm{V}_p:=\left(\Mean\left(\abs{V}^p\right)\right)^{1/p}$.
It is easily seen that $\Leb_p(\PP)$ is a reflexive Banach space and $\Leb_q(\PP)$ is a dual space of $\Leb_p(\PP)$.
For any $V\in\Leb_p(\PP)$ and any $W\in\Leb_q(\PP)$, their dual bilinear product is given by $\Mean\left(VW\right)$.
If $V\neq0$, then the subdifferential $\partial\norm{\cdot}_p(V)$ has a unique element
\[
W:=\frac{\abs{V}^{p-1}sign(V)}{\norm{V}_p^{p-1}}\in\Leb_q(\PP),
\]
and the characterizing subdifferential of norm shows that
\[
\norm{V}_p=\Mean(VW).
\]
Therefore, we have
\begin{equation}\label{eq:subdiff-inverse}
\frac{V}{\norm{V}_p}=\abs{W}^{q-1}sign(W).
\end{equation}
For more details of Banach spaces we refer readers to \cite{Megginson1998}.

Let $S:\Domain\times\Sample\to\RR$ be a stochastic process on $(\Sample,\Filter,\PP)$.
Thus, we define a multi-kernel of order $m$ by
\[
K_m\left(\vz_1,\vz_2,\cdots,\vz_m\right):=\Mean\left(S_{\vz_1}S_{\vz_2}\cdots S_{\vz_m}\right),
\quad\text{for }\vz_1,\vz_2,\ldots,\vz_m\in\Domain.
\]
Specially, if the mean of $S$ is equal to $0$, then $K_2$ is the classical covariance kernel of $S$. In the same manner, if the mean of $S$ is equal to $0$, then we say $K_m$ a \emph{covariance multi-kernel} of $S$ when $m$ is even.
Clearly, $K_m$ is well-defined if and only if $S_{\vx}\in\Leb_m\left(\PP\right)$ for all $\vx\in\Domain$.
For convenience, we assume that $K_m$ is always \emph{well-defined} and $m$ is always \emph{even}.

\subsection{Strictly Positive Definite Tensors and Strictly Positive Definite Multi-Kernels}\label{sec:PDTPDMK}

We review some notations and operations of tensors defined as in \cite{QiChenChen2019}.
Let $\vA:=\left(a_{i_1i_2\cdots i_m}\right)_{i_1,i_2,\ldots,i_m=1}^{n,n,\ldots,n}$ be a $m$th order $n$th dimensional tensor. If all entries of $\vA$ are invariant under any permutation of the indices, then we say $\vA$ a symmetric tensor.
Given a $\vc\in\RR^n$, the tensor multiplications are defined as
\[
\vA\vc^{m-1}:=\left(\sum_{i_1,i_2,\ldots,i_{m-1}=1}^{n,n,\ldots,n}
a_{ii_1i_2\cdots i_{m-1}}c_{i_1}c_{i_2}\cdots c_{i_{m-1}}\right)_{i=1}^n\in\RR^n,
\]
and
\[
\vA\vc^{m}:=\sum_{i_1,i_2,\ldots,i_{m}=1}^{n,n,\ldots,n}
a_{i_1i_2\cdots i_{m}}c_{i_1}c_{i_2}\cdots c_{i_{m}}\in\RR.
\]
If $\vA\vc^m\geq0$ for any $\vc\in\RR^n$, then $\vA$ is said a semi-positive definite tensor.
If $\vA\vc^m>0$ for any $\vc\neq0$, then $\vA$ is said a positive definite tensor.
If $\left(\vb-\vc\right)\cdot\left(\vA\vb^{m-1}-\vA\vc^{m-1}\right)>0$ for any $\vb\neq\vc$,
then $\vA$ is said a strictly positive definite tensor.
Clearly, if $\vA$ is a strictly positive definite tensor, then $\vA$ is also a positive definite tensor.
Moreover, if $m=2$, then $\vA$ is a strictly positive definite matrix if and only if $\vA$ is a positive definite matrix.
For more details of tensors we refer readers to \cite{QiChenChen2019}.

If any tensor driven by a multi-kernel $K$ is a (strictly or semi-)positive definite tensor, then we say $K$ a
(strictly or semi-)positive definite multi-kernel such as in \cite[Definition~3.1]{Ye2023}.
Now we prove that $K_m$ is a symmetric strictly positive definite multi-kernel under an additional condition.

\begin{theorem}\label{Thm:PDKer}
If $K_2$ is a positive definite kernel,
then $K_m$ is a symmetric strictly positive definite multi-kernel.
\end{theorem}
\begin{proof}
We take any distinct $\vx_1,\vx_2,\ldots,\vx_n\in\Domain$.
Let a tensor
\[
\vA_{mn}:=\left(K_m\left(\vx_{i_1},\vx_{i_2},\cdots,\vx_{i_m}\right)\right)_{i_1,i_2,\ldots,i_m=1}^{n,n,\ldots,n}.
\]
If we verify that $\vA_{mn}$ is a symmetric strictly positive definite tensor, then the proof will be straightforward by \cite[Definition~3.1]{Ye2023}.

Clearly, $\vA_{mn}$ is symmetric.
Next, we take any $\vb,\vc\in\RR^n$ with $\vb\neq\vc$.
As shown in \cite[Definition~4.1]{QiChenChen2019}, we will verify that
\[
\left(\vb-\vc\right)\cdot\left(\vA_{mn}\vb^{m-1}-\vA_{mn}\vc^{m-1}\right)>0.
\]
Let $\valpha:=\left(b_1S_{\vx_1},b_2S_{\vx_2},\cdots,b_nS_{\vx_n}\right)$
and
$\vbeta:=\left(c_1S_{\vx_1},c_2S_{\vx_2},\cdots,c_nS_{\vx_n}\right)$.
Thus, we have
\[
\begin{split}
\vA_{mn}\vb^{m-1}&=
\left(\sum_{i_1,i_2,\ldots,i_{m-1}=1}^{n,n,\ldots,n}
K_m\left(\vx_{i},\vx_{i_1},\vx_{i_2}\cdots,\vx_{i_{m-1}}\right)b_{i_1}b_{i_2}\cdots b_{i_{m-1}}
\right)_{i=1}^{n}\\
&=\left(
\Mean\left(S_{\vx_i}\sum_{i_1,i_2,\ldots,i_{m-1}=1}^{n,n,\ldots,n}
b_{i_1}S_{\vx_{i_1}}b_{i_2}S_{\vx_{i_2}}\cdots b_{i_{m-1}}S_{\vx_{i_{m-1}}}\right)
\right)_{i=1}^{n}\\
&=\left(\Mean\left(S_{\vx_i}
\sum_{i_1,i_2,\ldots,i_{m-1}=1}^{n,n,\ldots,n}\alpha_{i_1}\alpha_{i_2}\cdots\alpha_{i_{m-1}}
\right)\right)_{i=1}^{n}\\
&=\left(
\Mean\left(S_{\vx_i}\left(\sum_{j=1}^{n}\alpha_j\right)^{m-1}
\right)\right)_{i=1}^{n},
\end{split}
\]
and
\[
\vA_{mn}\vc^{m-1}=\left(
\Mean\left(S_{\vx_i}\left(\sum_{j=1}^{n}\beta_j\right)^{m-1}
\right)\right)_{i=1}^{n}.
\]
This ensures that
\[
\left(\vb-\vc\right)\cdot\left(\vA_{mn}\vb^{m-1}-\vA_{mn}\vc^{m-1}\right)
=\Mean\left(
\left(\sum_{i=1}^n\alpha_i-\sum_{i=1}^n\beta_i\right)
\left(\left(\sum_{j=1}^{n}\alpha_j\right)^{m-1}-\left(\sum_{j=1}^{n}\beta_j\right)^{m-1}\right)
\right).
\]

Let $\alpha:=\sum_{i=1}^n\alpha_i$ and $\beta:=\sum_{i=1}^n\beta_i$. Thus, we have
\begin{equation}\label{PDKer-1}
\left(\vb-\vc\right)\cdot\left(\vA_{mn}\vb^{m-1}-\vA_{mn}\vc^{m-1}\right)
=\Mean\left(\left(\alpha-\beta\right)\left(\alpha^{m-1}-\beta^{m-1}\right)\right).
\end{equation}
Since $m$ is even, $m-1$ is odd.
Therefore, we assert that $\left(\alpha-\beta\right)\left(\alpha^{m-1}-\beta^{m-1}\right)\geq0$.
Since $K_2$ is a positive definite kernel, $\vA_{2n}$ is a positive definite matrix.
Thus, we have
\[
\Mean\left(\left(\alpha-\beta\right)^2\right)=\left(\vb-\vc\right)\cdot\left(\vA_{2n}\vb-\vA_{2n}\vc\right)
=\vA_{2n}\left(\vb-\vc\right)^2>0
\]
This ensures that
\begin{equation}\label{PDKer-2}
\Mean\left(\left(\alpha-\beta\right)\left(\alpha^{m-1}-\beta^{m-1}\right)\right)>0.
\end{equation}
Combining Equations \eqref{PDKer-1} and \eqref{PDKer-2}, we can assert that
$\vA_{mn}$ is a strictly positive definite tensor.
\end{proof}

Clearly, $K_2$ is a strictly positive definite kernel if and only if $K_2$ is a positive definite kernel.
Moreover, if we remove the condition that $K_2$ is a positive definite kernel, then we can still show that
$K_m$ is a semi-positive definite multi-kernel,
because $\vA_{mn}$ is a semi-positive definite tensor as in the proof of Theorem \ref{Thm:PDKer}.

\section{Theory of Stochastic Approximation}\label{sec:Theory}

We assume that $\vx_1,\vx_2,\ldots,\vx_n$ are any \emph{distinct} elements in $\Domain$.
Let $\vy:=\left(y_1,y_2,\ldots,y_n\right)$.
By a similar argument in \cite{Ye2023}, we will employ a multi-kernel $K_m$ to construct an estimator for non-noise or noise data.
Let a tensor function
\[
\vB_{mn}(\vx):=\left(K_m\left(\vx,\vx_{i_1},\vx_{i_2},\ldots,\vx_{i_{m-1}}\right)\right)_{i_1,i_2,\ldots,i_{m-1}=1}^{n,n,\ldots,n},\quad\text{for }\vx\in\Domain.
\]
Thus, $\left(\vB_{mn}\left(\vx_i\right)\right)_{i=1}^{n}=\vA_{mn}$.
Clearly, $\vA_{mn}$ is always a semi-positive definite tensor.
If $K_2$ is a positive definite kernel, then Theorem~\ref{Thm:PDKer} ensures that $\vA_{mn}$ is a symmetric strictly positive definite tensor.
Thus, \cite[Proposition~2.2]{Ye2023} ensures that a multi-linear system
\begin{equation}\label{eq:MLsys}
\vA_{mn}\vc^{m-1}=\vy,
\end{equation}
has a unique solution.
Under non-noise conditions, if $y_i=f(\vx_i)$ for $i=1,2,\ldots,n$, then an approximate solution is well constructed by
\[
f(\vx)\approx s_{mn}(\vx):=\vB_{mn}(\vx)\vc_0^{m-1},\quad\text{for }\vx\in\Domain,
\]
where the coefficient $\vc_0$ is computed by the multi-linear system~\eqref{eq:MLsys}.
Under noise conditions, if $y_i=f(\vx_i)+\epsilon_i$ for $i=1,2,\ldots,n$, then
we choose a nonnegative parameter $\lambda$ dependent on the noises to construct another approximate solution
\[
f(\vx)\approx s_{mn}^{\lambda}(\vx):=\vB_{mn}(\vx)\vc_{\lambda}^{m-1},\quad\text{for }\vx\in\Domain,
\]
where the coefficient $\vc_{\lambda}$ is computed by a regularized minimization
\begin{equation}\label{eq:Regsys}
\min_{\vc\in\RR^n}\frac{1}{n}\norm{\vA_{mn}\vc^{m-1}-\vy}_2^2+\lambda\vA_{mn}\vc^m.
\end{equation}
If $\lambda=0$, then the multi-linear system \eqref{eq:MLsys} and the regularized minimization \eqref{eq:Regsys} are equivalent. For solving the multi-linear system \eqref{eq:MLsys}, we need the condition that $\vA_{mn}$ is a strictly positive definite tensor. For solving the regularized minimization \eqref{eq:Regsys}, we do not need that $\vA_{mn}$ is a (strictly) positive definite tensor. But, $\vA_{mn}$ is always a semi-positive definite tensor. According to the multi-linear system \eqref{eq:MLsys}, $s_{mn}\left(\vx_i\right)=\left(\vA_{mn}\vc^{m-1}\right)_{i}=y_i$ for $i=1,2,\ldots,n$.
But, $s_{mn}^{\lambda}$ may not satisfy the interpolation.
If the mean of $S$ is equal to $0$, then $\vA_{2n}$ is a covariance matrix of $S_{\vx_1},S_{\vx_2},\ldots,S_{\vx_n}$,
and thus $\vA_{mn}$ is said a covariance tensor of $S_{\vx_1},S_{\vx_2},\ldots,S_{\vx_n}$.
For the classical kriging interpolation, the related covariance matrixes are used to approximate the perdition.
In this article, we employ the related covariance tensors to construct the estimators.

\subsection{Optimal Recovery of Estimators by Tensors}\label{sec:OptRec}

We first look at the non-noise conditions. The optimal recovery of $s_{mn}$ will be used to verify its error bounds in Section~\ref{sec:ErrAnal}

\begin{theorem}\label{Thm:OptRec}
If $K_2$ is a positive definite kernel,
then there exists a unique random variable $V_{mn}\in\Leb_{m/(m-1)}\left(\PP\right)$ such that
\[
\norm{V_{mn}}_{m/(m-1)}=\min_{V\in\Leb_{m/(m-1)}\left(\PP\right)}
\norm{V}_{m/(m-1)}\text{ subject to }\Mean\left(VS_{\vx_i}\right)=y_i\text{ for }i=1,2,\ldots,n,
\]
and
\[
\Mean\left(V_{mn}S_{\vx}\right)=s_{mn}(\vx),\quad\text{for all }\vx\in\Domain,
\]
where the coefficient $\vc_0$ of $s_{mn}$ is uniquely solvable from the multi-linear system~\eqref{eq:MLsys}.
\end{theorem}
\begin{proof}
If $\vy=0$, then we take $V_{mn}=0$ and $\vc_0=0$. Next, we will complete the proof if $\vy\neq0$.
Let
\[
V_{mn}:=\sum_{i_1,i_2,\ldots,i_{m-1}=1}^{n,n,\ldots,n}
S_{\vx_{i_1}}S_{\vx_{i_2}}\cdots S_{\vx_{i_{m-1}}}c_{i_1}c_{i_2}\cdots c_{i_{m-1}}.
\]
Thus, we have
\[
\begin{split}
\Mean\left(V_{mn}S_{\vx}\right)&=\sum_{i_1,i_2,\ldots,i_{m-1}=1}^{n,n,\ldots,n}
\Mean\left(S_{\vx}S_{\vx_{i_1}}S_{\vx_{i_2}}\cdots S_{\vx_{i_{m-1}}}\right)c_{i_1}c_{i_2}\cdots c_{i_{m-1}}\\
&=\sum_{i_1,i_2,\ldots,i_{m-1}=1}^{n,n,\ldots,n}
K_m\left(\vx,\vx_{i_1},\vx_{i_2},\cdots,\vx_{i_{m-1}}\right)c_{i_1}c_{i_2}\cdots c_{i_{m-1}}\\
&=\vB_{mn}(\vx)\vc^{m-1}=s_{mn}\left(\vx\right).
\end{split}
\]
This shows that $\Mean\left(V_{mn}S_{\vx_i}\right)=s_{mn}\left(\vx_i\right)=y_i$ for $i=1,2,\ldots,n$.
Since
$S_{\vx_1},S_{\vx_2},\ldots,S_{\vx_n}\in\Leb_{m}\left(\PP\right)$, we have $V_{mn}\in\Leb_{m/(m-1)}\left(\PP\right)$.
Let
\[
\Aset(\vy):=\left\{V\in\Leb_{m/(m-1)}\left(\PP\right):\Mean\left(VS_{\vx_i}\right)=y_i\text{ for }i=1,2,\ldots,n\right\}.
\]
Thus, $V_{mn}\in\Aset(\vy)$. This ensures that $\Aset(\vy)$ is nonempty.
Thus, we take any minimizer $\hat{V}$ of $\norm{\cdot}_{m/(m-1)}$ over $\Aset(\vy)$.
It is easy to check that $\hat{V}\neq0$, because $\vy\neq0$.
Since $S_{\vx_1},S_{\vx_2},\ldots,S_{\vx_n}$ can be seen as input linear-functional data,
\cite[Lemma~7]{Ye2025} ensures that there exists a $\vb\in\RR^n$ such that
\[
\sum_{i=1}^{n}b_iS_{\vx_i}\in\partial\norm{\cdot}_{m/(m-1)}\left(\hat{V}\right).
\]
Applying Equation~\eqref{eq:subdiff-inverse}, we have
\[
\hat{V}=\norm{\hat{V}}_{m/(m-1)}\abs{\sum_{j=1}^{n}b_jS_{\vx_j}}^{m-2}\left(\sum_{i=1}^{n}b_iS_{\vx_i}\right).
\]
Let $\hat{\vc}:=\norm{\hat{V}}_{m/(m-1)}^{1/(m-1)}\vb$. Thus, we have
\[
\hat{V}=\sum_{i_1,i_2,\ldots,i_{m-1}=1}^{n,n,\ldots,n}
S_{\vx_{i_1}}S_{\vx_{i_2}}\cdots S_{\vx_{i_{m-1}}}\hat{c}_{i_1}\hat{c}_{i_2}\cdots\hat{c}_{i_{m-1}}.
\]
Since $\Mean\left(\hat{V}S_{\vx_i}\right)=y_i$ for $i=1,2,\ldots,n$, we can assert that
\[
\vA_{mn}\hat{\vc}^{m-1}=\vy.
\]
We conclude from the uniqueness of the solution of the multi-linear system~\eqref{eq:MLsys} that
$\hat{\vc}=\vc_0$, hence that $\hat{V}=V_{mn}$, and finally that $V_{mn}$ is a minimizer of $\norm{\cdot}_{m/(m-1)}$ over $\Aset(\vy)$.
\end{proof}

Next, we investigate the noise conditions. The proof of the regularized minimization will be checked by the representer theorems in \cite[Section~4.1]{Ye2025}.

\begin{theorem}\label{Thm:RegMin}
If $\lambda>0$,
then there exists a unique random variable $V_{mn}^{\lambda}\in\Leb_{m/(m-1)}\left(\PP\right)$
such that
\[
\frac{1}{n}\sum_{i=1}^n\abs{\Mean\left(V_{mn}^{\lambda}S_{\vx_i}\right)-y_i}^2+
\lambda\norm{V_{mn}^{\lambda}}_{m/(m-1)}^{m/(m-1)}
=
\min_{V\in\Leb_{m/(m-1)}\left(\PP\right)}\frac{1}{n}\sum_{i=1}^n\abs{\Mean\left(VS_{\vx_i}\right)-y_i}^2+
\lambda\norm{V}_{m/(m-1)}^{m/(m-1)},
\]
and
\[
\Mean\left(V_{mn}^{\lambda}S_{\vx}\right)=s_{mn}^{\lambda}(\vx),
\quad\text{for all }\vx\in\Domain,
\]
where the coefficient $\vc_{\lambda}$ of $s_{mn}^{\lambda}$ is uniquely solvable from the regularized minimization \eqref{eq:Regsys}.
\end{theorem}
\begin{proof}
For any fixed $\vc\in\RR^n$, we take
\[
V_{\vc}:=\sum_{i_1,i_2,\ldots,i_{m-1}=1}^{n,n,\ldots,n}
S_{\vx_{i_1}}S_{\vx_{i_2}}\cdots S_{\vx_{i_{m-1}}}c_{i_1}c_{i_2}\cdots c_{i_{m-1}}.
\]
Since
$S_{\vx_1},S_{\vx_2},\ldots,S_{\vx_n}\in\Leb_{m}\left(\PP\right)$, we have $V_{\vc}\in\Leb_{m/(m-1)}\left(\PP\right)$.
As in the proof of Theorem~\ref{Thm:OptRec}, we assert that
\[
\frac{1}{n}\sum_{i=1}^n\abs{\Mean\left(V_{\vc}S_{\vx_i}\right)-y_i}^2+
\lambda\norm{V_{\vc}}_{m/(m-1)}^{m/(m-1)}
=
\frac{1}{n}\norm{\vA_{mn}\vc^{m-1}-\vy}_2^2+\lambda\vA_{mn}\vc^m.
\]
Next, since the loss function $t\mapsto\abs{t-y}^2$ is convex on $\RR$
and the regularized function $z\mapsto z^{m/(m-1)}$ is strictly increasing and strictly convex on $\RR_{+}$,
\cite[Lemma~4]{Ye2025} and its supplement ensure that
there exists a unique minimizer $V_{mn}^{\lambda}$ of the regularized minimization
\[
\min_{V\in\Leb_{m/(m-1)}\left(\PP\right)}\frac{1}{n}\sum_{i=1}^n\abs{\Mean\left(VS_{\vx_i}\right)-y_i}^2+
\lambda\norm{V}_{m/(m-1)}^{m/(m-1)}.
\]
If we verify that there exists a $\vc_{\lambda}\in\RR^n$ such that $V_{\vc_{\lambda}}=V_{mn}^{\lambda}$, then the proof will be straightforward by the construction of $V_{\vc_{\lambda}}$.
Since $S_{\vx_1},S_{\vx_2},\ldots,S_{\vx_n}$ can be seen as input linear-functional data, \cite[Theorem~1]{Ye2025} ensures that there exists a $\vb\in\RR^n$ such that
\[
\sum_{i=1}^{n}b_iS_{\vx_i}\in\partial\norm{\cdot}_{m/(m-1)}\left(V_{mn}^{\lambda}\right).
\]
If $V_{mn}^{\lambda}=0$, then we take $\vc_{\lambda}=0$.
If $V_{mn}^{\lambda}\neq0$, then
Equation~\eqref{eq:subdiff-inverse} shows that
\[
V_{mn}^{\lambda}=\norm{V_{mn}^{\lambda}}_{m/(m-1)}
\abs{\sum_{j=1}^{n}b_jS_{\vx_j}}^{m-2}\left(\sum_{i=1}^{n}b_iS_{\vx_i}\right).
\]
Thus, we take $\vc_{\lambda}:=\norm{V_{mn}^{\lambda}}_{m/(m-1)}^{1/(m-1)}\vb$.
This ensures that $V_{mn}^{\lambda}=V_{\vc_{\lambda}}$.
\end{proof}

In the proof of Theorem \ref{Thm:RegMin}, we do not need that $K_m$ is a strictly positive definite kernel.
Thus, we do not need the condition that $K_2$ is a positive definite kernel in Theorem \ref{Thm:RegMin}.

\subsection{Error Analysis of Estimators by Tensors}\label{sec:ErrAnal}

We first look at the error bounds of $\abs{s_{mn}-f}$ under the non-noise conditions.
For any $\vx\in\Domain$, we define a generalized \emph{power function} by
\[
P_{mn}(\vx):=\min_{\vb\in\RR^n}\norm{S_{\vx}-\sum_{i=1}^nb_iS_{\vx_i}}_m.
\]
Thus, we have
\[
P_{mn}(\vx)=\min_{\vb\in\RR^n}\left(\vA^{\ast}_{mn}\vb_{\ast}^{m}\right)^{1/m},
\]
where $\vb_{\ast}:=\left(1,-\vb\right)$ and
\[
\vA^{\ast}_{mn}:=\left(K_m\left(\vx_{i_1},\vx_{i_2},\cdots,\vx_{i_m}\right)\right)_{i_1,i_2,\ldots,i_m=0}^{n,n,\ldots,n},
\]
with $\vx_0:=\vx$.
Clearly, $P_{2n}(\vx)$ is the same as a classical power function in \cite[Section~11.1]{Wendland2005},
and $P_{2n}(\vx)^2$ is equal to the variance of the best prediction for kriging interpolation.

\begin{theorem}\label{Thm:ErrBound}
Suppose that $U\in\Leb_{m/(m-1)}\left(\PP\right)$.
If $K_2$ is a positive definite kernel, then
\[
\abs{s_{mn}(\vx)-f(\vx)}\leq2\norm{U}_{m/(m-1)}P_{mn}(\vx),\quad\text{for }\vx\in\Domain.
\]
\end{theorem}
\begin{proof}
Theorem~\ref{Thm:OptRec} ensures that
\[
\Mean\left(V_{mn}S_{\vx_i}\right)-
\Mean\left(US_{\vx_i}\right)
=\Mean\left(V_{mn}S_{\vx_i}\right)-f\left(\vx_i\right)=\Mean\left(V_{mn}S_{\vx_i}\right)-y_i=0,
\]
for $i=1,2,\ldots,n$. Thus,
\[
\begin{split}
s_{mn}\left(\vx\right)-f\left(\vx\right)&=
\Mean\left(V_{mn}S_{\vx}\right)-
\Mean\left(US_{\vx}\right)\\
&=\Mean\left(\left(V_{mn}-U\right)S_{\vx}\right)-
\Mean\left(\left(V_{mn}-U\right)\sum_{i=1}^nb_iS_{\vx_i}\right)\\
&=\Mean\left(\left(V_{mn}-U\right)\left(S_{\vx}-\sum_{i=1}^nb_iS_{\vx_i}\right)\right),
\end{split}
\]
for any $\vb\in\RR^n$
Since $\norm{V_{mn}}_{m/(m-1)}\leq\norm{U}_{m/(m-1)}$ by Theorem~\ref{Thm:OptRec}, we have
\[
\abs{s_{mn}\left(\vx\right)-f\left(\vx\right)}
\leq\norm{V_{mn}-U}_{m/(m-1)}\norm{S_{\vx}-\sum_{i=1}^nb_iS_{\vx_i}}_{m}
\leq2\norm{U}_{m/(m-1)}\norm{S_{\vx}-\sum_{i=1}^nb_iS_{\vx_i}}_{m}.
\]
Therefore, we can assert that
\[
\abs{s_{mn}\left(\vx\right)-f\left(\vx\right)}
\leq
2\norm{U}_{m/(m-1)}\min_{\vb\in\RR^n}\norm{S_{\vx}-\sum_{i=1}^nb_iS_{\vx_i}}_{m}.
\]
\end{proof}

Theorem~\ref{Thm:ErrBound} shows that the error bounds of $\abs{s_{mn}-f}$ are mainly dependent on the generalized power functions.
Thus, we can compute the convergence rates of $s_{mn}$ only using the input data and the multi-kernel such as in \cite[Section~6]{Ye2024}.
This approach is different from the classical convergence analysis of finite difference, finite element, and finite volume.

Next, we will verify the convergence of $s_{mn}^{\lambda}$ using the convergence theorems of regularized learning for linear-functional data in \cite[Section~4.3]{Ye2025}.

\begin{lemma}\label{Lm:ConvAnal}
Suppose that $\Domain$ is compact. Further suppose that $\left\{\vx_n\right\}_{n=1}^{\infty}$ is a countable subset of $\Domain$. If $K_m$ is continuous, then $\left\{S_{\vx_n}\right\}_{n=1}^{\infty}$ is a precompact subset of $\Leb_{m}\left(\PP\right)$.
\end{lemma}
\begin{proof}
Since $\Domain$ is compact, $\left\{\vx_n\right\}_{n=1}^{\infty}$ is a precompact subset of $\RR^d$.
The proof is completed by showing that $\left\{S_{\vz_n}\right\}_{n=1}^{\infty}$ is convergent in $\Leb_{m}\left(\PP\right)$ for any convergent sequence $\left\{\vz_n\right\}_{n=1}^{\infty}$ in $\Domain$.
Let $\left\{\vz_n\right\}_{n=1}^{\infty}$ converge to $\vz_0$. Thus, $\vz_0\in\Domain$.
Since $K_m$ is continuous, we have
\[
\Mean\left(S_{\vz_n}-S_{\vz_0}\right)^m
=\sum_{i=0}^m(-1)^i\binom{m}{i}K_m(\vz_n,\cdots,\vz_n,\vz_0,\cdots,\vz_0)
\to0,\quad\text{when }n\to\infty.
\]
\end{proof}

\begin{theorem}\label{Thm:ConvAnal}
Suppose that $U\in\Leb_{m/(m-1)}\left(\PP\right)$ is the unique exact solution.
Suppose that $\Domain$ is compact and its volume is nonzero.
Further suppose that $\left\{\vx_i\right\}_{i=1}^{n}$ are uniformly distributed in $\Domain$ for any $n\in\NN$.
If $K_m$ is continuous and $\left\{\lambda_n\right\}_{n=1}^{\infty}$ is a positive decreasing sequence such that
\[
\lim_{n\to\infty}\lambda_n=0,\quad\lim_{n\to\infty}\frac{\max_{i=1,2,\ldots,n}\abs{\epsilon_i}^2}{\lambda_n}=0,
\]
then
\[
\lim_{n\to\infty}\int_{\Domain}\abs{s_{mn}^{\lambda_n}(\vx)-f(\vx)}^2\ud\vx=0.
\]
\end{theorem}
\begin{proof}
Since $K_m$ is continuous, $\vx\mapsto\Mean\left(VS_{\vx}\right)$ is continuous for any $V\in\Leb_{m/(m-1)}\left(\PP\right)$.
Let
\[
R(V):=\frac{1}{vol\left(\Domain\right)}\int_{\Domain}\abs{\Mean\left(VS_{\vx}\right)-f(\vx)}^2\ud\vx,\quad\text{for }V\in\Leb_{m/(m-1)}\left(\PP\right).
\]
Thus, the integration of $R(V)$ is well-defined for all $V\in\Leb_{m/(m-1)}\left(\PP\right)$.
Since $f(\vx)=\Mean\left(US_{\vx}\right)$, we have
\[
\min_{V\in\Leb_{m/(m-1)}\left(\PP\right)}R(V)=R(U)=0.
\]

Let
\[
R_n(V):=\frac{1}{n}\sum_{i=1}^n\abs{\Mean\left(VS_{\vx_i}\right)-y_i}^2,\quad\text{for }V\in\Leb_{m/(m-1)}\left(\PP\right).
\]
We first check the conditions (I) and (II) of \cite[Theorem~5]{Ye2025}.
Since $y_i=f(\vx_i)+\epsilon_i$ for $i=1,2,\ldots,n$, we have
\[
\frac{1}{n}\sum_{i=1}^n\abs{\Mean\left(VS_{\vx_i}\right)-f(\vx_i)}^2-\frac{1}{n}\sum_{i=1}^n\abs{\epsilon_i}^2
\leq
R_n(V)\leq
\frac{1}{n}\sum_{i=1}^n\abs{\Mean\left(VS_{\vx_i}\right)-f(\vx_i)}^2+\frac{1}{n}\sum_{i=1}^n\abs{\epsilon_i}^2.
\]
It is easy to check that $\max_{i=1,2,\ldots,n}\abs{\epsilon_i}^2\to0$ when $n\to\infty$. Thus
\[
\lim_{n\to\infty}\frac{1}{n}\sum_{i=1}^n\abs{\epsilon_i}^2=0.
\]
This ensures that
\begin{equation}\label{eq:ConvAnal-1}
\lim_{n\to\infty}R_n(V)=\lim_{n\to\infty}\frac{1}{n}\sum_{i=1}^n\abs{\Mean\left(VS_{\vx_i}\right)-f(\vx_i)}^2.
\end{equation}
Moreover, since $\left\{\vx_i\right\}_{i=1}^{n}$ are uniformly distributed in $\Domain$,
the Monte Carlo integration ensures that
\begin{equation}\label{eq:ConvAnal-2}
\lim_{n\to\infty}\frac{1}{n}\sum_{i=1}^n\abs{\Mean\left(VS_{\vx_i}\right)-f(\vx_i)}^2=R(V).
\end{equation}
Combining Equations \eqref{eq:ConvAnal-1} and \eqref{eq:ConvAnal-2}, we can assert that
\[
\lim_{n\to\infty}R_n(V)=R(V),
\quad\text{for any }V\in\Leb_{m/(m-1)}\left(\PP\right).
\]
This shows that the condition (I) holds true.
Clearly, a countable set $\cup_{n=1}^{\infty}\left\{S_{\vx_i}\right\}_{i=1}^{n}$ can be seen as input linear-functional data.
Lemma~\ref{Lm:ConvAnal} ensures that $\cup_{n=1}^{\infty}\left\{S_{\vx_i}\right\}_{i=1}^{n}$ is a precompact subset of $\Leb_{m}\left(\PP\right)$. It is easy to check that the loss function $t\mapsto\abs{t-y}^2$ is local Lipschitz continuous. This shows that the condition (II) holds true.

Next, we check another condition of \cite[Theorem~5]{Ye2025}.
Since
\[
\frac{R_n\left(U\right)}{\lambda_n}
=\frac{\sum_{i=1}^n\abs{f(\vx_i)-y_i}^2}{n\lambda_n}
\leq\frac{\max_{i=1,2,\ldots,n}\abs{\epsilon_i}^2}{\lambda_n},
\]
we have
\[
\lim_{n\to\infty}\frac{R_n\left(U\right)}{\lambda_n}
=
\lim_{n\to\infty}\frac{\max_{i=1,2,\ldots,n}\abs{\epsilon_i}^2}{\lambda_n}
=0.
\]

Finally, Theorem~\ref{Thm:RegMin} ensures that $V_{mn}^{\lambda_n}$ is the unique minimizer of the regularized minimization
\[
\min_{V\in\Leb_{m/(m-1)}\left(\PP\right)}R_n\left(V\right)+\lambda_n\norm{V}_{m/(m-1)}^{m/(m-1)}.
\]
Therefore, \cite[Theorem~5]{Ye2025} ensures that
\[
\lim_{n\to\infty}R\left(V_{mn}^{\lambda_n}\right)=R\left(U\right)=0.
\]
Since $s_{mn}^{\lambda_n}\left(\vx\right)=\Mean\left(V_{mn}^{\lambda_n}S_{\vx}\right)$, we have
\[
\lim_{n\to\infty}\int_{\Domain}\abs{s_{mn}^{\lambda_n}(\vx)-f(\vx)}^2\ud\vx
=\lim_{n\to\infty}\int_{\Domain}\abs{\Mean\left(V_{mn}^{\lambda_n}S_{\vx}\right)-f(\vx)}^2\ud\vx
=0.
\]
\end{proof}

For the Monte Carlo integration, the data points are usually chosen randomly.
Generally speaking, the probability space of data points is different from the probability space of the stochastic process.
To simplify the discussions, we focus on one probability space.
In the proof of Theorem~\ref{Thm:ConvAnal}, we remove the samples with zero probability to hold the convergence deterministically for the Monte Carlo integration.
Thus, we take the data points certainly such that $s_{mn}^{\lambda_n}$ is deterministic and the data points can be various at each $n$th approximate step such as in \cite[Example~1]{Ye2025}.
Moreover, the convergence of Theorem \ref{Thm:ConvAnal} still holds true almost surely if the data points are taken randomly.
As in the same proof of Theorem \ref{Thm:ConvAnal} for regular Lebesgue integration, the convergence of the approximate solutions also holds true for another integration such as spherical integration.

\section{Numerical Examples}\label{sec:NumExa}

Now we look at a stochastic model given by a Gaussian process.
Let $\Domain$ be a compact subset of $\RR^d$. Thus, $\Domain$ is a closed and bounded subset.
Let $S$ be a Gaussian process with mean $0$ and covariance kernel $K$, where
$K$ is a continuous positive definite kernel.
Thus, the Mercer’s theorem ensures that there exist positive eigenvalues $\mu_1\geq\mu_2\geq\cdots\mu_k\geq\cdots$
and orthonormal eigenfunctions $e_1,e_2,\ldots,e_k,\ldots$, that is,
\[
\int_{\Domain}K(\vx,\vz)e_k(\vz)\ud\vz=\mu_ke_k(\vx),\quad\text{for all }k\in\NN,
\]
such that
\[
K(\vx,\vz)=\sum_{k=1}^{\infty}\mu_ke_k(\vx)e_k(\vz),\quad\text{for }\vx,\vz\in\Domain.
\]
Let
\[
\phi_k:=\mu_k^{1/2}e_k,\quad\text{for all }k\in\NN.
\]
Thus, the Karhunen-Lo\'eve expansion assures that there exist i.i.d. standard normal variables
$\zeta_1,\zeta_2,\ldots,\zeta_k,\ldots$ such that
\[
S_{\vx}=\sum_{k=1}^{\infty}\zeta_k\phi_k(\vx),\quad\text{for }\vx\in\Domain.
\]
If $U=\sum_{k=1}^{\infty}\zeta_k\alpha_k$, then $f(\vx)=\sum_{k=1}^{\infty}\alpha_k\phi_k(\vx)$.
Thus, $\int_{\Domain}f(\vx)e_k(\vx)\ud\vx=\alpha_k\mu_k^{1/2}$.
Clearly,
\[
K_2\left(\vz_1,\vz_2\right)=K\left(\vz_1,\vz_2\right)=\sum_{k=1}^{\infty}\phi_k(\vz_1)\phi_k(\vz_2),
\]
for $\vz_1,\vz_2\in\Domain$.
Applying the expansion of $S$, we can assert that
\[
\begin{split}
K_4\left(\vz_1,\vz_2,\vz_3,\vz_4\right)=&
3\sum_{k=1}^{\infty}\phi_k(\vz_1)\phi_k(\vz_2)\phi_k(\vz_3)\phi_k(\vz_4)+
\sum_{k_1,k_2=1,k_1\neq k_2}^{\infty}\phi_{k_1}(\vz_1)\phi_{k_1}(\vz_2)\phi_{k_2}(\vz_3)\phi_{k_2}(\vz_4)\\
&+\sum_{k_1,k_2=1,k_1\neq k_2}^{\infty}\phi_{k_1}(\vz_1)\phi_{k_1}(\vz_3)\phi_{k_2}(\vz_2)\phi_{k_2}(\vz_4)\\
&+\sum_{k_1,k_2=1,k_1\neq k_2}^{\infty}\phi_{k_1}(\vz_1)\phi_{k_1}(\vz_4)\phi_{k_2}(\vz_2)\phi_{k_2}(\vz_3),
\end{split}
\]
for $\vz_1,\vz_2,\vz_3,\vz_4\in\Domain$, because
\[
\Mean\left(\zeta_k\right)=0,\quad
\Mean\left(\zeta_k^2\right)=1,\quad
\Mean\left(\zeta_k^3\right)=0,\quad
\Mean\left(\zeta_k^4\right)=3,\quad
\text{for all }k\in\NN.
\]
This shows that the multi-kernels can be computed by the eigenvalues and eigenfunctions.
Moreover, we look at the special multi-kernels defined as in \cite{Ye2023}, that is,
\[
\Phi_2\left(\vz_1,\vz_2\right):=\sum_{k=1}^{\infty}\phi_k(\vz_1)\phi_k(\vz_2),
\]
and
\[
\Phi_4\left(\vz_1,\vz_2,\vz_3,\vz_4\right):=\sum_{k=1}^{\infty}\phi_k(\vz_1)\phi_k(\vz_2)\phi_k(\vz_3)\phi_k(\vz_4),
\]
for $\vz_1,\vz_2,\vz_3,\vz_4\in\Domain$. Thus, we have
\[
K_2\left(\vz_1,\vz_2\right)=\Phi_2\left(\vz_1,\vz_2\right),
\]
and
\[
K_4\left(\vz_1,\vz_2,\vz_3,\vz_4\right)=3\Phi_4\left(\vz_1,\vz_2,\vz_3,\vz_4\right)
+\Psi_4\left(\vz_1,\vz_2,\vz_3,\vz_4\right),
\]
where
\[
\begin{split}
\Psi_4\left(\vz_1,\vz_2,\vz_3,\vz_4\right):=&\sum_{k_1,k_2=1,k_1\neq k_2}^{\infty}\phi_{k_1}(\vz_1)\phi_{k_1}(\vz_2)\phi_{k_2}(\vz_3)\phi_{k_2}(\vz_4)\\
&+\sum_{k_1,k_2=1,k_1\neq k_2}^{\infty}\phi_{k_1}(\vz_1)\phi_{k_1}(\vz_3)\phi_{k_2}(\vz_2)\phi_{k_2}(\vz_4)\\
&+\sum_{k_1,k_2=1,k_1\neq k_2}^{\infty}\phi_{k_1}(\vz_1)\phi_{k_1}(\vz_4)\phi_{k_2}(\vz_2)\phi_{k_2}(\vz_3).
\end{split}
\]
Moreover, the Wick–Isserlis formula assures that
\[
K_4\left(\vz_1,\vz_2,\vz_3,\vz_4\right)=
K\left(\vz_1,\vz_2\right)K\left(\vz_3,\vz_4\right)
+K\left(\vz_1,\vz_3\right)K\left(\vz_2,\vz_4\right)
+K\left(\vz_1,\vz_4\right)K\left(\vz_2,\vz_3\right).
\]
This is consistent with
\[
\Phi_2\left(\vz_1,\vz_2\right)\Phi_2\left(\vz_3,\vz_4\right)
+\Phi_2\left(\vz_1,\vz_3\right)\Phi_2\left(\vz_2,\vz_4\right)
+\Phi_2\left(\vz_1,\vz_4\right)\Phi_2\left(\vz_2,\vz_3\right)
-3\Phi_4\left(\vz_1,\vz_2,\vz_3,\vz_4\right)=
\Psi_4\left(\vz_1,\vz_2,\vz_3,\vz_4\right).
\]
We will construct the estimators of $f(\vx)$ using $K_2$ and $K_4$ such as Section~\ref{sec:Theory}.

\begin{example}\label{exa:IntFun}
Let $\Domain:=[0,1]^2$. We look at synthetic data given by the Franke’s function, that is,
\[
\begin{split}
f(\vx)=&\frac{3}{4}\exp\left(-\frac{\left(9x_1-2\right)^2}{4}-\frac{\left(9x_2-2\right)^2}{4}\right)
+\frac{3}{4}\exp\left(-\frac{\left(9x_1+1\right)^2}{49}-\frac{\left(9x_2+1\right)^2}{10}\right)\\
&+\frac{1}{2}\exp\left(-\frac{\left(9x_1-7\right)^2}{4}-\frac{\left(9x_2-3\right)^2}{4}\right)
-\frac{1}{5}\exp\left(-\left(9x_1-4\right)^2-\left(9x_2-7\right)^2\right),
\end{split}
\]
for $\vx\in\Domain$. We choose the Halton data points $\vx_1,\vx_2,\ldots,\vx_n\in\Domain$ to create the exact data values, that is, $y_1=f\left(\vx_1\right),y_2=f\left(\vx_2\right),\ldots,y_n=f\left(\vx_n\right)$.
We employ the eigenvalues and eigenfunctions of Gaussian kernels to construct $s_{2n}(\vx)$ and $s_{4n}(\vx)$ under non-noise conditions, that is,
\[
\mu_{k_1k_2}=\frac{2^{k_1+k_2}}{k_1!k_2!},\quad
e_{k_1k_2}(\vx)=
\left(\theta x_1\right)^{k_1}\left(\theta x_2\right)^{k_2}\exp\left(-\theta x_1^2-\theta x_2^2\right),
\quad\text{for }\left(k_1,k_2\right)\in\NN^2,
\]
where $\theta$ is a positive shape parameter correlated to the Gaussian kernel.
In Figure~\ref{fig:FrankeFun}, we develop a fast algorithm to compute the numerical solutions of $s_{2n}$ and $s_{4n}$
using the same techniques in \cite{ChenFuLiYe2024}.
\begin{figure}
\centering
\begin{minipage}{0.48\textwidth}
  \centering
  \includegraphics[width=\textwidth, height=0.88\textwidth]{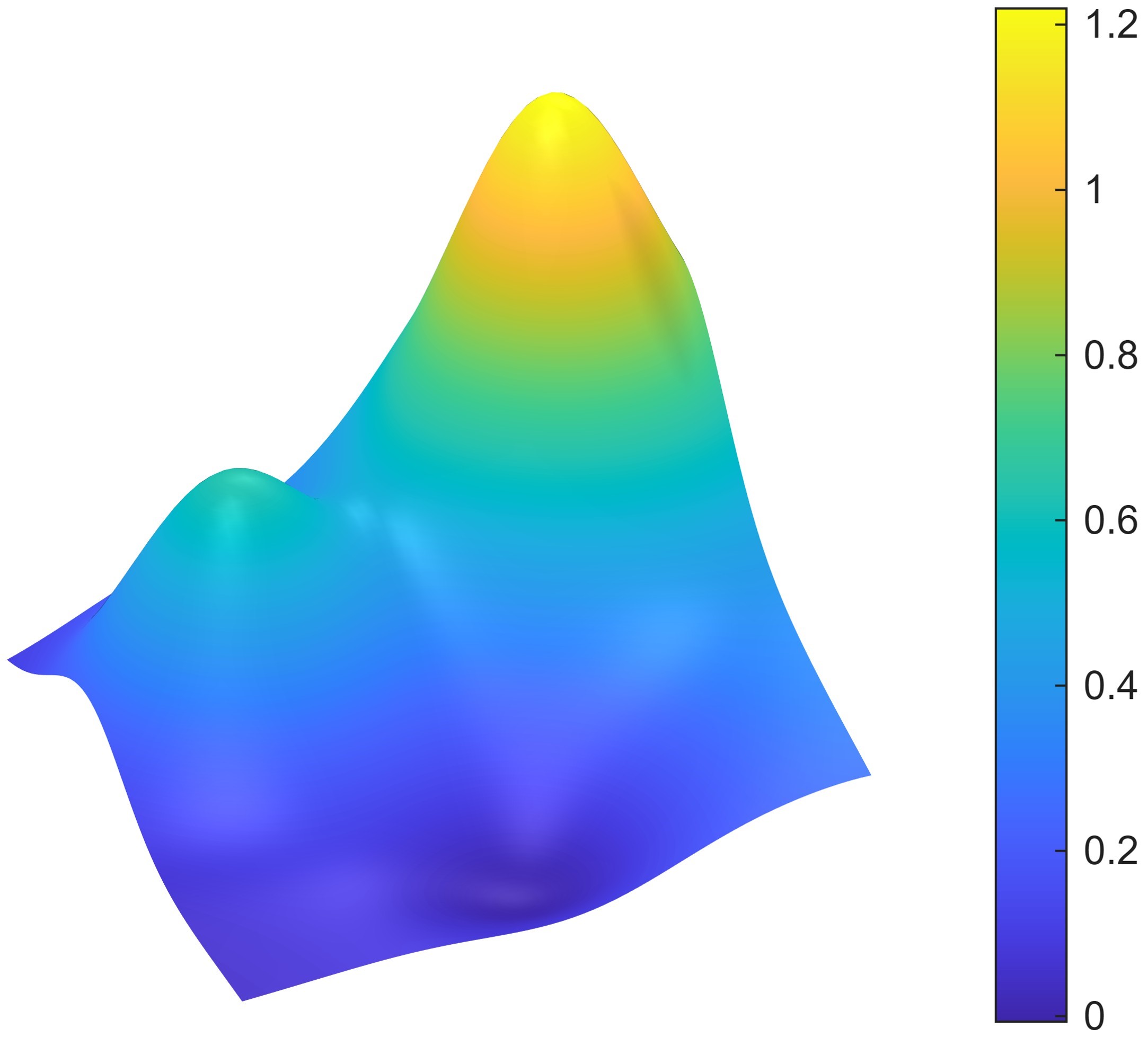}
  Approximate values of $s_{2n}$
\end{minipage}
\hfill
\begin{minipage}{0.48\textwidth}
  \centering
  \includegraphics[width=\textwidth, height=0.88\textwidth]{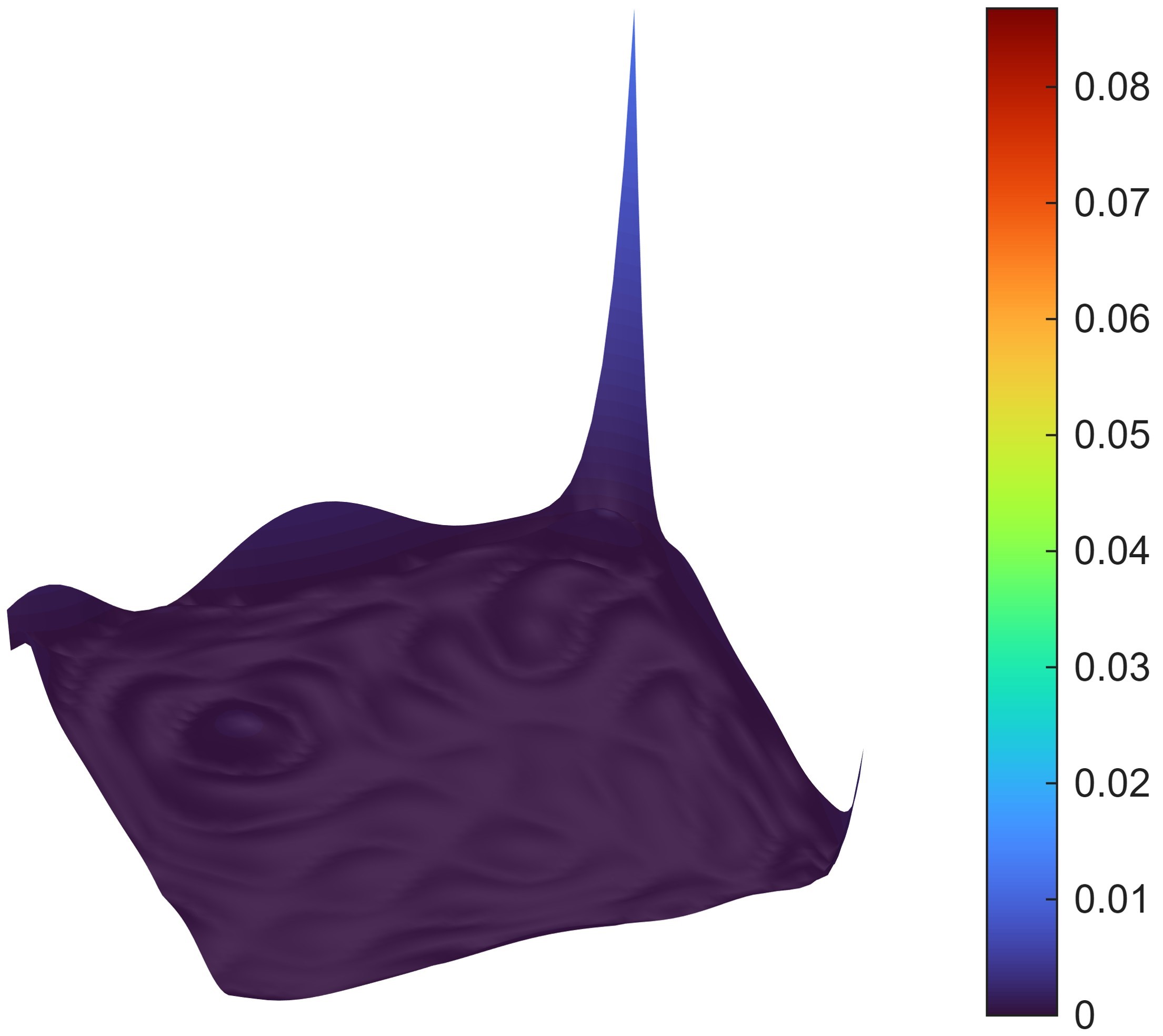}
  Absolute errors of $\abs{s_{2n}-f}$
\end{minipage}

\vspace{1em}

\begin{minipage}{0.48\textwidth}
  \centering
  \includegraphics[width=\textwidth, height=0.88\textwidth]{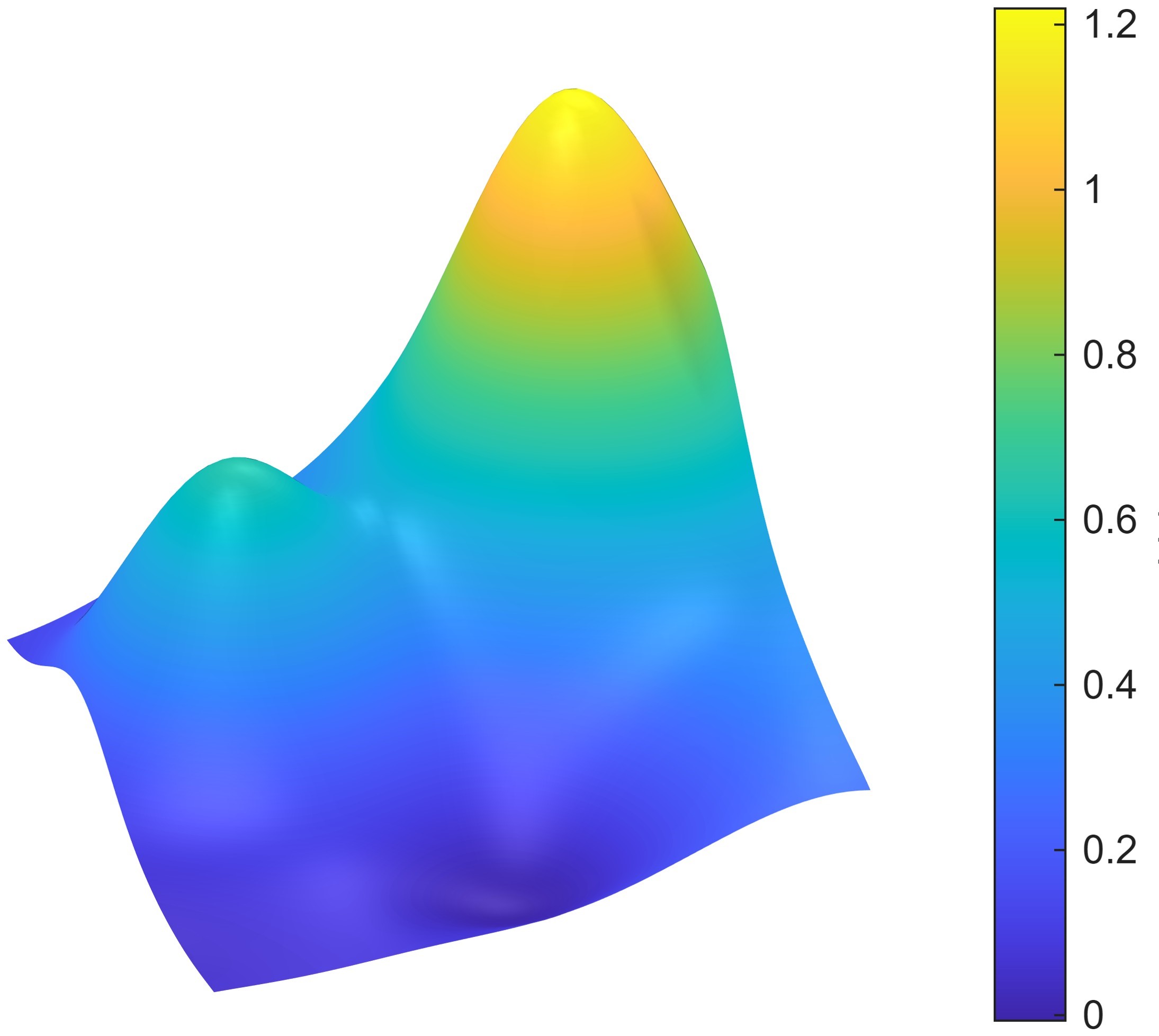}
  Approximate values of $s_{4n}$
\end{minipage}
\hfill
\begin{minipage}{0.48\textwidth}
  \centering
  \includegraphics[width=\textwidth, height=0.88\textwidth]{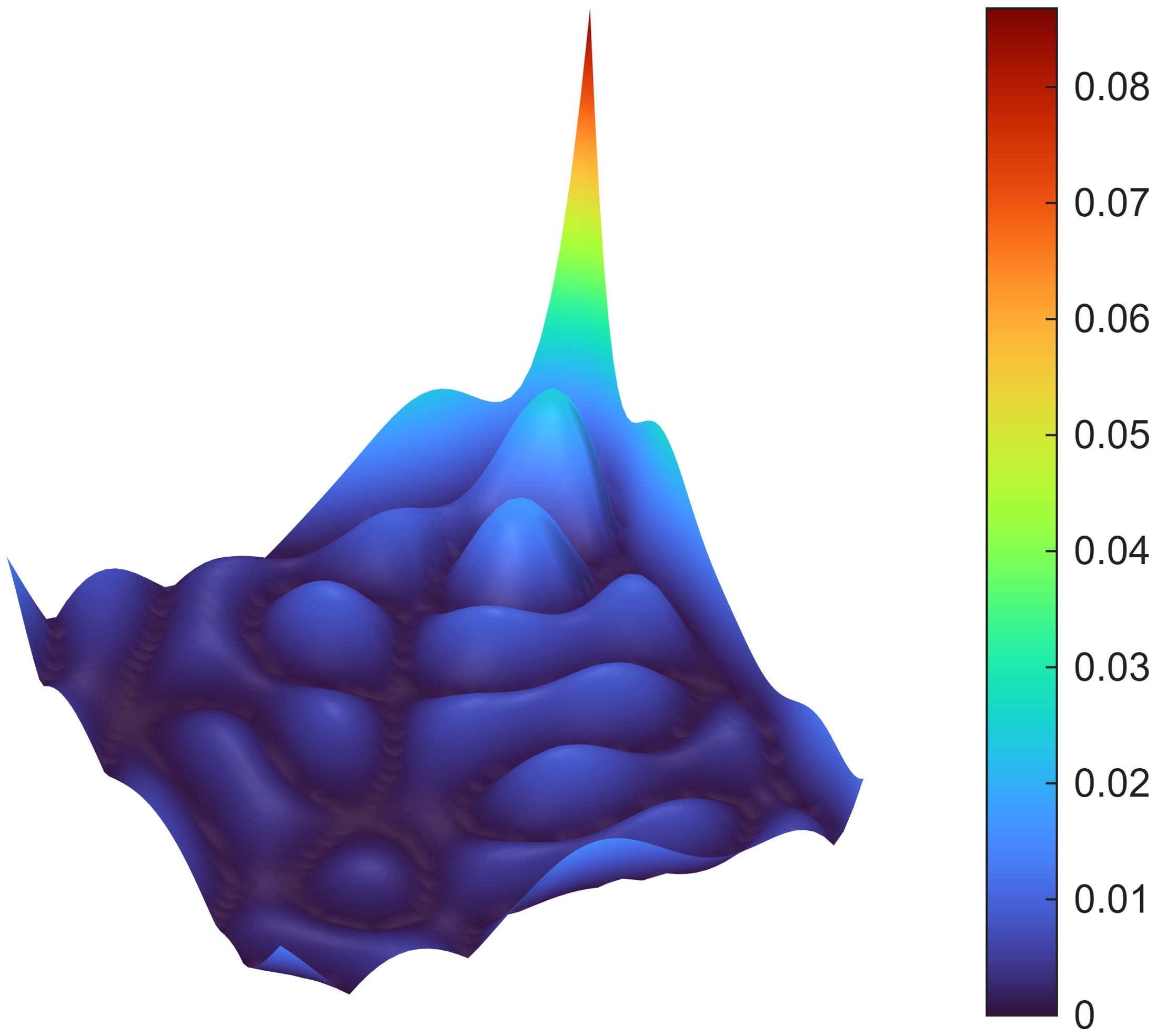}
  Absolute errors of $\abs{s_{4n}-f}$
\end{minipage}

\caption{Numerical examples of the Franke’s function for Halton points $n=289$ using positive definite tensors based on the Gaussian kernel with shape parameter $\theta=15$.}\label{fig:FrankeFun}

\end{figure}
\end{example}

\begin{example}\label{exa:RealData}
We look at the real-world data such as the Meuse data set comprising of heavy metals measured in
 the top soil in a flood plain along the river Meuse.
We employ the eigenvalues and eigenfunctions of Brownian bridge kernels to construct $s_{2n}^{\lambda}(\vx)$ and $s_{4n}^{\lambda}(\vx)$ under noise conditions, that is,
\[
\mu_{k_1k_2}=\frac{1}{k_1^2k_2^2\pi^4},\quad
e_{k_1k_2}(\vx)=2\sin\left(k_1\pi x_1\right)\sin\left(k_2\pi x_2\right),\quad\text{for }\left(k_1,k_2\right)\in\NN^2.
\]
In Figure~\ref{fig:MeuseData}, we compute the numerical solutions of $s_{2n}^{\lambda}$ and $s_{4n}^{\lambda}$
with the regularization parameter $\lambda=0.01$ for the data of zinc and lead similar as the fast algorithm in \cite{ChenFuLiYe2024}. According to the numerical experiments, we find that the estimators provide more details when the orders of the related positive definite tensors are higher.
\begin{figure}
\centering
\begin{minipage}{0.45\textwidth}
  \centering
  \includegraphics[width=\textwidth, height=\textwidth]{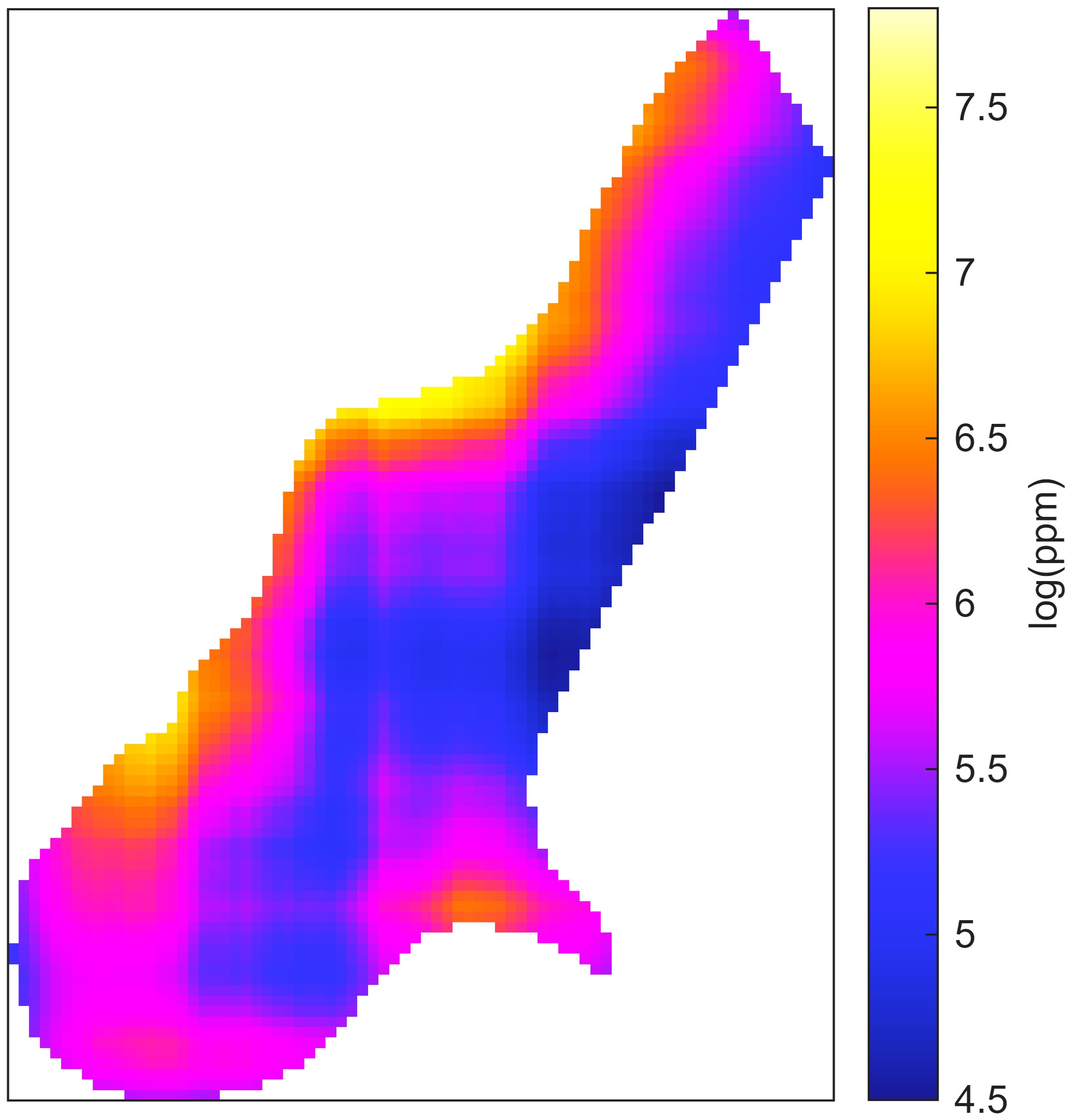}
  Approximate values of $s_{2n}^{\lambda}$ for Zinc
\end{minipage}
\hfill
\begin{minipage}{0.45\textwidth}
  \centering
  \includegraphics[width=\textwidth, height=\textwidth]{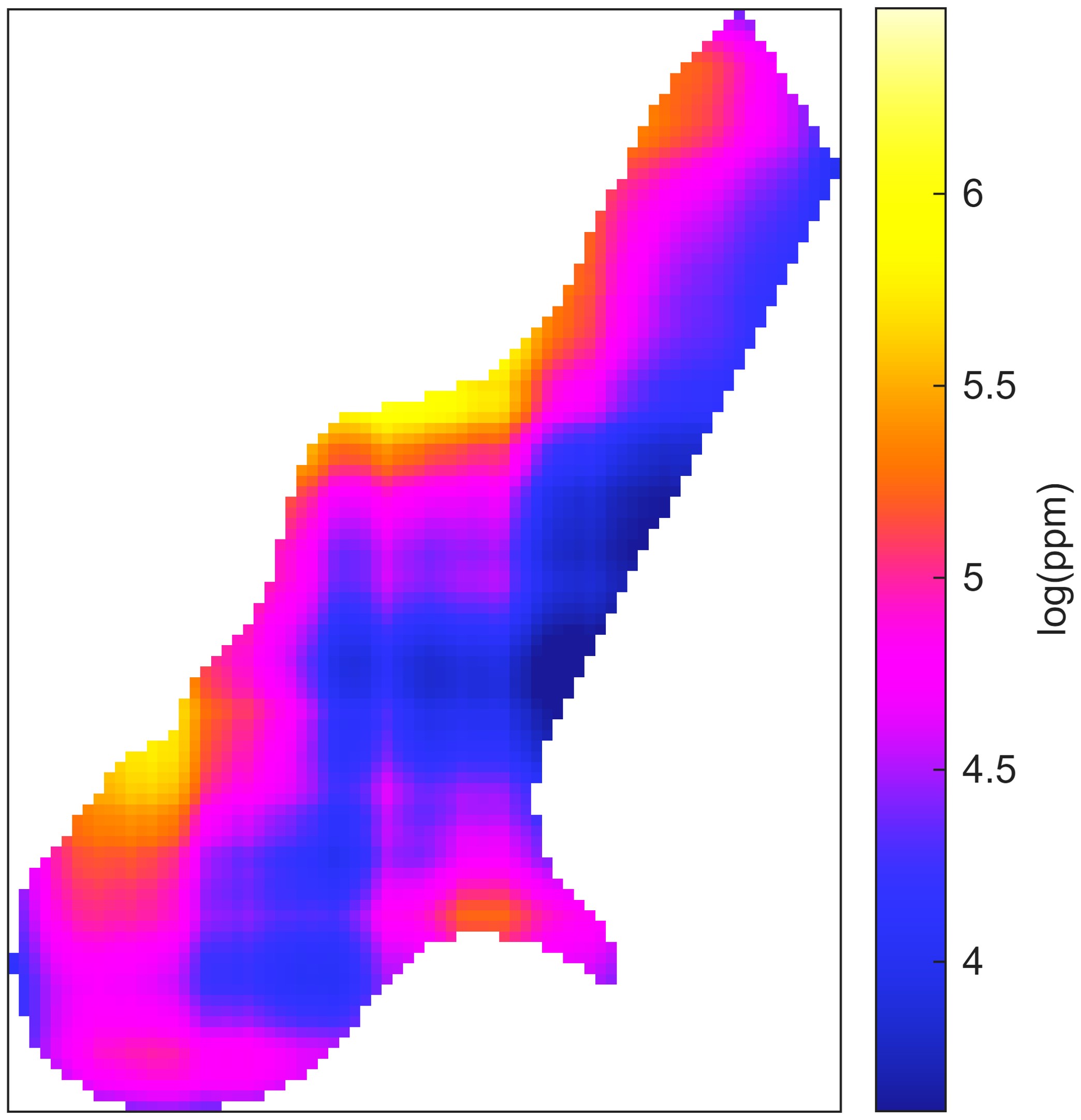}
  Approximate values of $s_{2n}^{\lambda}$ for Lead
\end{minipage}

\vspace{1em}

\begin{minipage}{0.45\textwidth}
  \centering
  \includegraphics[width=\textwidth, height=\textwidth]{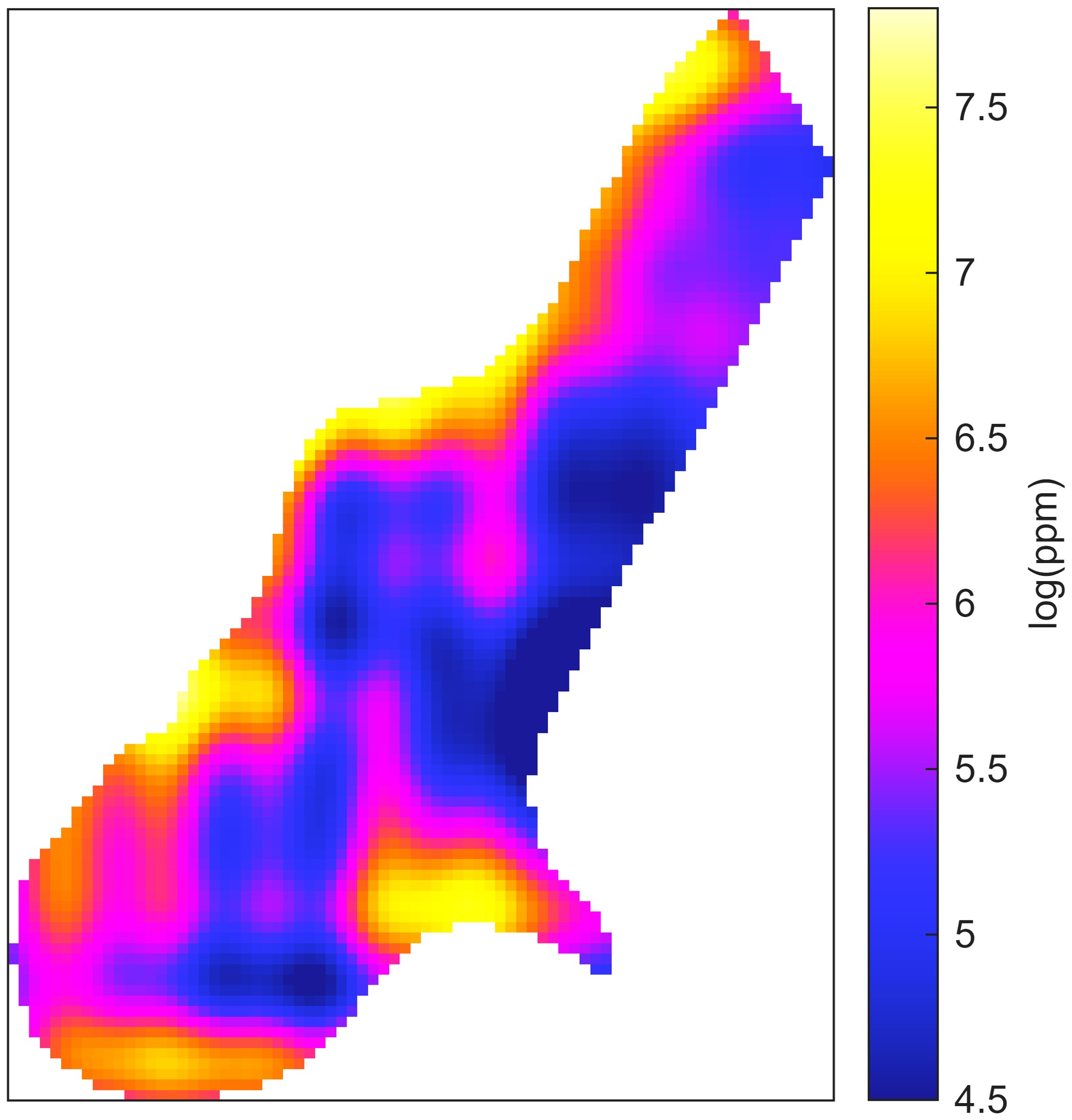}
  Approximate values of $s_{4n}^{\lambda}$ for Zinc
\end{minipage}
\hfill
\begin{minipage}{0.45\textwidth}
  \centering
  \includegraphics[width=\textwidth, height=\textwidth]{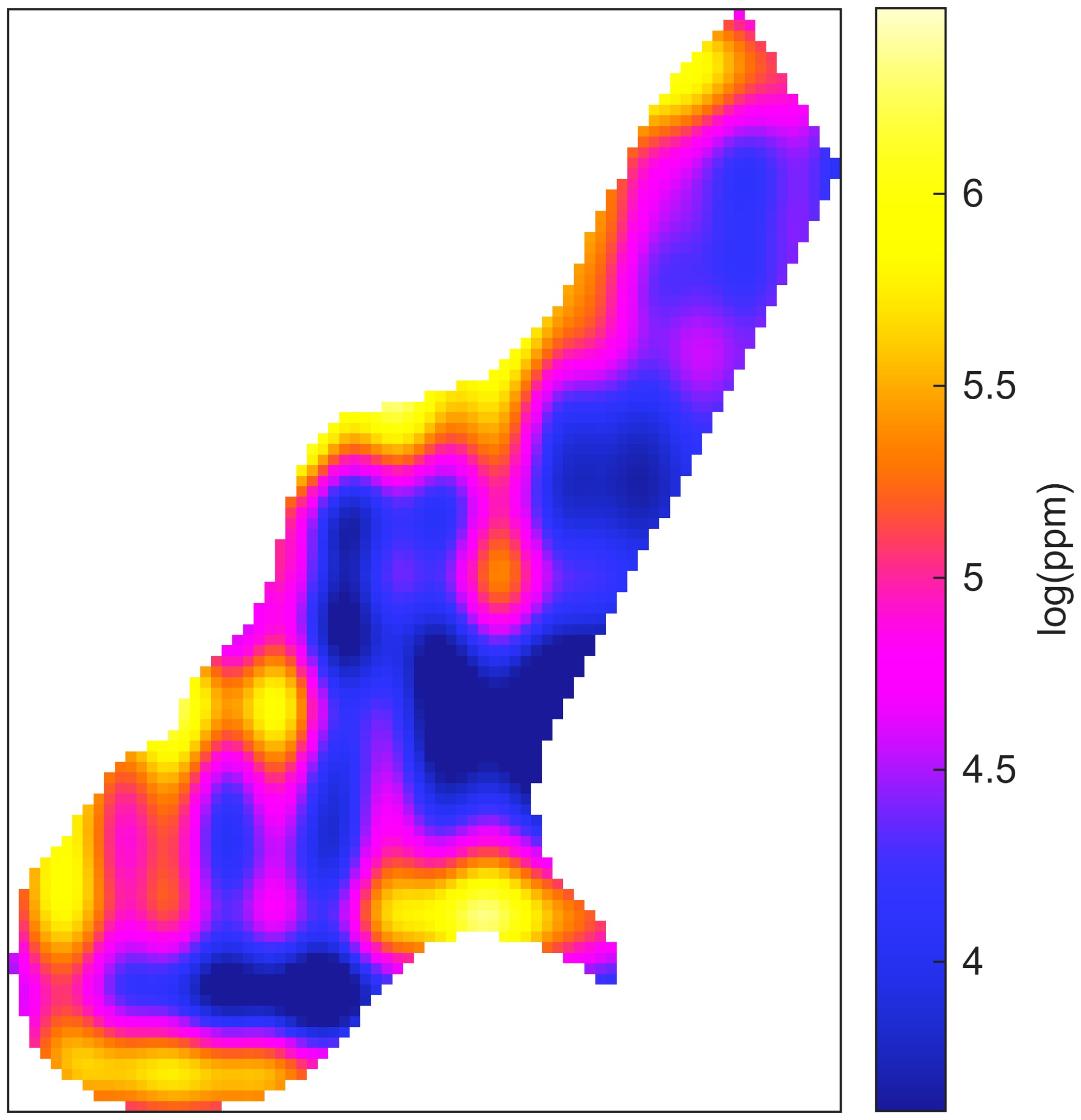}
  Approximate values of $s_{4n}^{\lambda}$ for Lead
\end{minipage}

\caption{Approximate recovery of the Meuse data for observation points $n=155$ using positive definite tensors based on the Brownian bridge kernel.}\label{fig:MeuseData}

\end{figure}
\end{example}

\begin{remark}
In this article, we use the meta theory of regularized learning in \cite{Ye2025} to 
discuss the stochastic approximation. Different from the classical kriging methods, the observed data 
equivalently transferred to stochastic data are viewed as linear-functional data. 
This ensures that the stochastic problems can be solved by the methods of regularized learning in Banach spaces.    
As in this section, we find a new connection of meshfree approximation and kriging interpolations
using the positive definite multi-kernels and the positive definite tensors. 
Similar to the results in \cite{ScheuererSchabackSchlather2013}, the estimators for stochastic data in probability spaces 
are consistent with the formulas of estimations for deterministic data in reproducing kernel Banach spaces 
mentioned in \cite{Ye2023}.
Thus, we notice that the deterministic and
stochastic approaches are strongly correlated to one problem.
\end{remark}

\acknowledgements{\rm We sincerely thank the Macao Centre for Mathematical Sciences for the invitation to participate in the event of commemoration of the 115th anniversary of Hua Loo-Keng. }

\end{document}